\documentclass[12pt,reqno]{amsart}

\usepackage{mathtools}
\usepackage{amsfonts}
\usepackage{amsmath}
\usepackage{amsthm}
\usepackage{ytableau}
\usepackage{amssymb}
\usepackage{multirow}
\usepackage{hyperref}
\usepackage{comment}
\usepackage{natbib}
\usepackage{blindtext}
\usepackage{enumitem}
\usepackage{hyperref}
\usepackage{cleveref}
\usepackage{cellspace}
\usepackage{ytableau}
\usepackage[table]{xcolor}
\usepackage{tikz}
\usetikzlibrary{decorations.pathreplacing}
\usepackage{booktabs}
\usepackage{multirow}

\newtheorem{theorem}{Theorem}[section]
\newtheorem{lemma}[theorem]{Lemma}
\newtheorem{proposition}[theorem]{Proposition}
\newtheorem{corollary}[theorem]{Corollary}

\theoremstyle{definition}
\newtheorem{definition}[theorem]{Definition}

\theoremstyle{remark}
\newtheorem{example}[theorem]{Example}
\newtheorem{remark}[theorem]{Remark}
\newtheorem*{remark*}{Remark}
\newtheorem*{question*}{Question}

\newcommand{\wt}{\mathrm{wt}_q}
\newcommand{\wwt}{\widetilde{\mathrm{wt}}_q}
\newcommand{\qwt}{\mathrm{Wt}_q}
\newcommand{\qwwt}{\widetilde{\mathrm{Wt}}_q}
\newcommand{\coarm}{\mathrm{coarm}}
\newcommand{\arm}{\mathrm{arm}}
\newcommand{\csf}{\mathrm{CSF}_{h}(q)}
\newcommand{\Csf}{\mathrm{CSF}}

\newcommand{\inv}{\mathrm{inv}}
\newcommand{\quinv}{\mathrm{quinv}}
\newcommand{\Inv}{\mathrm{Inv}}
\newcommand{\Quinv}{\mathrm{Quinv}}
\newcommand{\Des}{\mathrm{Des}}
\newcommand{\up}{\mathrm{up}}
\newcommand{\Par}{\mathrm{Par}}
\newcommand{\stat}{\mathrm{recinv}}
\newcommand{\WDF}{\mathrm{WDF}}
\newcommand{\Q}{{H}^{(1)}}
\newcommand{\tQ}{{H}^{(2)}}
\newcommand{\QQ}{{H}^{(a)}}
\newcommand{\hh}{\widetilde H_{\lambda}(q,t)}
\newcommand{\tstat}{{\mathrm{recquinv}}}
\newcommand{\Stat}{\mathrm{stat}}
\newcommand{\Wwt}{\mathrm{WT}}
\newcommand{\aW}{\bold{W}}
\newcommand{\circled}[1]
{\tikz[baseline=-0.6ex]\node[draw=black,circle,inner sep=1.5pt]{$#1$};}
\title[Recursive statistics]{Recursive statistics for the monomial expansions of $q$-Whittaker and Hall--Littlewood functions}
\author[Basu]{Tirtharaj Basu}
\address{The Institute of Mathematical Sciences, A CI of Homi Bhabha National Institute, Chennai 600113, India}
\email{tirtharajb@imsc.res.in}
\author[Bhattacharya]{Aritra Bhattacharya}
\address{School of Mathematics and Statistics, Beijing Institute of Technology, Beijing 102400, China} 
\email{matharitra@gmail.com}
\date{\today}

\begin{document}

\subjclass[2020]{05E05}
\keywords{symmetric functions, Hall--Littlewood functions, $q$-Whittaker functions}

\maketitle
\begin{abstract}
    We present recursive statistics for the monomial expansion of $q$-Whittaker symmetric functions. We also present two statistics for the monomial expansion of modified Hall--Littlewood functions which are recursive versions of the formulae given by Haglund, Haiman and Loehr \cite{HHL} and Ayyer, Mandelshtam and Martin \cite{AMM}. We relate our formulae to counting points of varieties over finite fields. We also point out a monotonicity property of these recursive statistics.
\end{abstract}

\section{Introduction}
The modified Macdonald functions $\hh$, as $\lambda$ varies over the set of all integer partitions $\Par$, form a special class of symmetric functions over the field $\mathbb C(q,t)$.
Expanding $\hh$ into powers of $t$, we obtain
\begin{equation}\label{tPowers}
    \hh = H_{\lambda}(q)t^{0}+\cdots+W_{\lambda}(q)t^{n(\lambda)},
\end{equation}
where $H_{\lambda}(q)$ is the modified Hall--Littlewood symmetric function and $W_{\lambda}(q)$ is the $q$-Whittaker symmetric function, and $n(\lambda')=\sum_{i\geq 1}\binom{\lambda_{i}}{2}=\sum_{b\in \lambda}\arm(b)=\sum_{b\in\lambda}\coarm(b)$. Here $H_\lambda(q) = \widetilde{H}_\lambda(q,0) = q^{n(\lambda')}Q'_{\lambda'}(q^{-1})$, where $Q'_{\lambda}$ is as defined in \cite[p. 234, Exercise~7]{macdonald1998symmetric}. 

\subsection{The HHL and AMM formulae} Haglund, Haiman and Loehr \cite{HHL} gave a combinatorial formula for the monomial expansion of modified Macdonald polynomials in terms of the \textit{inv} and \textit{maj} statistics on fillings of Young diagrams. A ``dual" formula for the same using \textit{quinv} and \textit{maj} statistics was given by Ayyer, Mandelshtam and Martin \cite{AMM}. We now recall both formulae. Let $\lambda\in \Par$ and $T$ be any filling of $\lambda$ with positive integers. For a box $b \in \lambda$ let $\up(b)$ denote the box directly above it in the same column, if it exists. Define
$$\mathrm{Des}(T)=\{b\in\lambda\mid T(b)>T(\mathrm{up}(b))\} \qquad \hbox{ and } \qquad \mathrm{maj}(T)=\sum_{u\in \mathrm{Des}(T)}(\mathrm{leg}(u)+1)$$ with the convention that $T(\mathrm{up}(b))=\infty$ if $b$ is in the first row of $\lambda$. Let $\Inv(T)$ (resp. $\Quinv(T)$) denote the pairs $(b,b')$ of cells in $\lambda$ such that $b'$ is to the right (resp. left) of $b$ in the same row or to the left (resp. right) of $\up(b)$ in the same row of $\up(b)$ such that $T(b)>T(b')$. We say that \textit{$b$ Inv-attacks $b'$} (resp. \textit{$b$ Quinv-attacks $b'$}) if $(b,b')\in\Inv(T)$ (resp. $(b,b')\in\Quinv(T)$). These definitions are illustrated in Figure \ref{attackrelspic}.
\begin{figure}
\begin{align*}
	\ydiagram[*(gray)]{2,3+3}*[*(white) b]{0,2+1}*[*(white)]{7,6} \qquad \qquad \qquad & \qquad \qquad \ydiagram[*(gray)]{3+4,2}*[*(white) b]{0,2+1}*[*(white)]{7,6}
	\\
	\hbox{$b$ Inv-attacks the shaded boxes.} \qquad \qquad & \qquad \hbox{$b$ Quinv-attacks the shaded boxes.}
	\nonumber
\end{align*}
\caption{$\Inv$ and $\Quinv$ attacked boxes.}
\label{attackrelspic}
\end{figure}

Set 
$$\inv(T)=\#\Inv(T)-\sum_{b\in \Des(T)}\arm(b)$$
and 
$$\quinv(T)=\#\Quinv(T)-\sum_{b\in\Des(T)}\arm(\up(b)).$$ 
For $\Stat\in\{\inv,\quinv\}$, we have \cite{HHL,AMM}:
\begin{equation}\label{HHL-AMM}
    \widetilde H_{\lambda}(q,t)=\sum_{T:\lambda\to\mathbb{Z}_{>0}}q^{\Stat(T)}t^{\mathrm{maj}(T)}x^{T}.
\end{equation}

Let $\WDF(\lambda)$ (resp. $\Csf(\lambda)$) denote the set of weakly decreasing (resp. column strict) fillings on $\lambda$, i.e., fillings $T:\lambda\to\mathbb{Z}_{>0}$ such that $T(\up(b)) \geq T(b)$ (resp. $T(\up(b))< T(b)$) for all boxes $b$ in $\lambda$ except when $b$ is in the first row. Weakly decreasing fillings are equivalent to tabloids \cite[Definition~A.1.12]{butler} up to a transformation. 

From \eqref{tPowers} and \eqref{HHL-AMM}, one can obtain formulae for $q$-Whittaker and Hall--Littlewood functions:
$$W_{\lambda}(q)=\sum_{T\in \Csf(\lambda)}q^{\Stat(T)}x^{T} \qquad \hbox{ and } \qquad H_{\lambda}(q)=\sum_{T\in \WDF(\lambda)}q^{\Stat(T)}x^T,$$
where $\Stat\in\{\inv,\quinv\}$.

We explain the main results of this article in the following subsections.

\subsection{Recursive statistics for the monomial expansion of $W_{\lambda}$}\label{introW}
Let $T\in \Csf(\lambda)$. Assume that $n=\mathrm{max}_{b \in \lambda}T(b)$. Let $T^{(n)}=T$ and $T^{(n-1)}$ be the tableau obtained by removing the cells $b \in \lambda$ such that $T(b)=n$, and rearranging the columns to form a partition shape such that the corresponding permutation has the least length. Assume that $T^{(k)}$, say of shape $\lambda^{(k)}$, has been defined for $2\leq k\leq n$. Then let $T^{(k-1)}$ be the tableau obtained by removing the cells $b$ of $\lambda^{(k)}$ that satisfy $T^{(k)}(b)=k$, and rearranging the columns to form a partition shape $\lambda^{(k-1)}$ such that the corresponding permutation has the least length. 
For any $T\in\Csf(\lambda)$, define
\begin{equation}
  \wt(T)=\sum_{k=1}^{n}\sum_{\substack{b\in\lambda^{(k)}\\T^{(k)}(b)=k}}\mathrm{coarm}(b;\lambda^{(k)}).  
\end{equation}
\begin{theorem}\label{WTh}
    For $\lambda\in\Par$, we have
    \begin{equation*}
        W_{\lambda}(q)=\sum_{T\in\Csf(\lambda)}q^{n(\lambda')-\wt(T)}x^{T}.
    \end{equation*}
\end{theorem}
For any cell $b\in \lambda^{(i)}$, let $R_{i}(b)$ denote the row number of $b$ in $ \lambda^{(i)}$. For any $T\in\Csf(\lambda)$, define \begin{equation}
  \wwt(T)=\sum_{i=1}^{n}\sum_{\substack{b\in\lambda^{(i)}\\T^{(i)}(b)=i}}(\arm(b;\lambda^{(i)})+\lambda^{(i)}_{R_{i}(b)+1}).  
\end{equation}
A formula ``dual" to the formula in Theorem \ref{WTh} is given in the following theorem.

\begin{theorem}\label{WTh1}
    For $\lambda\in\Par$, we have
    \begin{equation*}
        W_{\lambda}(q)=\sum_{T\in\Csf(\lambda)}q^{n(\lambda')-\wwt(T)}x^{T}.
    \end{equation*}
\end{theorem}
Theorem \ref{WTh} and Theorem \ref{WTh1} look cleaner if expressed using $\widetilde W_{\lambda}(q)=q^{n(\lambda')}W_{\lambda}(q^{-1})$, the $q$-reversal of $W_{\lambda}$:
$$\widetilde W_{\lambda}(q) = \sum_{T\in\Csf(\lambda)}q^{\wt(T)}x^{T}= \sum_{T\in\Csf(\lambda)}q^{\wwt(T)}x^{T}.$$

Note that $n(\lambda')-\wt(T)$ and $n(\lambda')-\wwt(T)$ may not be equal to $\inv(T)$ or $\quinv(T)$. For example, if $T = \ytableaushort{12,43}$, then $n(\lambda')-\wt(T) = 2$ and $n(\lambda')-\wwt(T) = 0$, while $\inv(T) = \quinv(T) = 1$.

We now present an alternate interpretation of $\wt$ and $\wwt$.
\begin{definition}\label{newStat}
    Let $T\in\Csf(\lambda)$ with $n=\max_{b\in\lambda}T(b)$. Define $\qwt(T)$ and $\qwwt(T)$ recursively as follows: for $b\in\lambda$, let $r_{T}(b)$ (resp. $l_{T}(b)$) denote the number of boxes $b'$ to the right (resp. left) of $b$ in the same row such that $T(b')<T(b)$ and there is no box below $b'$. Then $\qwt(T):=\qwt(T^{(n-1)})+\sum_{\substack{b\in \lambda\\T(b)=n}}r_{T}(b)$ and $\qwwt(T):=\qwwt(T^{(n-1)})+\sum_{\substack{b\in \lambda\\T(b)=n}}l_{T}(b)$.
\end{definition}

\begin{proposition}\label{alternateInterpretationofWT}
    For $T\in\Csf(\lambda)$ , we have
    $n(\lambda')-\wt(T)=\qwt(T)$ and $n(\lambda')-\wwt(T)=\qwwt(T)$.
\end{proposition}

In Section \ref{WProof}, we provide a proof of Theorem \ref{WTh} and Theorem \ref{WTh1} using the branching rule \eqref{branchingRule}. In Section \ref{statproof}, we provide a proof of Proposition \ref{alternateInterpretationofWT}. In Section \ref{finiteFieldsW}, we show how the formula in Theorem~\ref{WTh} comes from counting points of the Spaltenstein variety over a finite field.

\subsection{Recursive statistics for the monomial expansion of $H_{\lambda}(q)$}\label{introHL}
Let $T\in\WDF(\lambda)$. Assume that $n=\mathrm{max}_{b \in \lambda}T(b)$. Let $^{(n)}T=T$ and $^{(n-1)}T$ be the tableau obtained by removing the cells $b \in \lambda$ such that $T(b)=1$, and rearranging the columns to form a partition shape such that the corresponding permutation has the least length. Assume that $^{(k)}T$, say of shape $^{(k)}\lambda$, has been defined for $2\leq k\leq n$. Then let $^{(k-1)}T$ be the tableau obtained by removing the cells $b$ of $^{(k)}\lambda$ that satisfy $^{(k)}T(b)=n-k+1$, and rearranging the columns to form a partition shape $^{(k-1)}\lambda$ such that the corresponding permutation has the least length. 
\begin{definition}
    Let $T\in \WDF(\lambda)$ with maximum entry $n$ and for $1\leq i\leq n$, $\stat_i(T)$ (resp. $\tstat_i(T)$) denote the number of elements in $\mathrm{Inv}({^{(i)}T})$ (resp. $\mathrm{Quinv}({^{(i)}T})$) of the form $(b_1,b_2)$ such that  ${^{(i)}T}(b_2)=n-i+1$. Define the number of \textit{recursive inversions} and \textit{recursive queue-inversions} to be \begin{equation}
    \stat(T)=\sum_{n\geq i\geq 1} \stat_i(T) \qquad \hbox{ and } \qquad \tstat(T)=\sum_{n\geq i\geq 1}{\tstat}_{i} (T). 
    \end{equation}
\end{definition}

\begin{theorem}\label{HLTh}
    For $\lambda\in\Par$, we have
    $$H_{\lambda}(q)=\sum_{T\in\WDF(\lambda)}q^{\stat(T)}x^{T}=\sum_{T\in\WDF(\lambda)}q^{\tstat(T)}x^{T}.$$
\end{theorem}

Note that $\stat(T)$ and $\tstat(T)$ may not be equal to $\inv(T)$ or $\quinv(T)$. For example, if $T = \ytableaushort{43,12}$, then $\stat(T) = 0$ and $\tstat(T) = 2$, while $\inv(T) = \quinv(T) = 1$.

\begin{remark}
    If we try to define analogous recursive versions of inversion and queue-inversion on $\Csf(\lambda)$, the respective functions are not symmetric in general. We discuss some counterexamples in  Section~\ref{furthercomments}.
\end{remark}

In Section \ref{HLProof}, we obtain a combinatorial proof of Theorem \ref{HLTh} using the branching rule of $H_{\lambda}(q)$ \eqref{branchingRuleHL}. In Section \ref{finiteFieldsHL}, we show how the formulae in Theorem~\ref{HLTh} come from counting points of the Steinberg variety over a finite field.

\subsection{Monotonicity of recursive statistics} We found the following monotonicity properties of the recursive statistics defined in the last two subsections. Given a filling $T$ of $\lambda$, if $T\in\Csf(\lambda)$ (resp. $T\in\WDF(\lambda)$), let $\widetilde T$ denote the tableau obtained by removing the boxes $b\in\lambda$  with the maximum (resp. minimum) entry and rearranging the columns to form a partition shape such that the corresponding permutation has the least length. The shape of $\widetilde T$ is denoted by $\widetilde\lambda$. We have the following result.

\begin{proposition}\label{monotonicity}
\begin{enumerate}
    \item For $T\in \Csf(\lambda)$, we have $n(\lambda')-\wt(T)\geq n(\widetilde{\lambda}')-\wt(\widetilde{T})$ and $n(\lambda')-\wwt(T)\geq n(\widetilde{\lambda}')-\wwt(\widetilde T)$.
    \item For $T\in \WDF(\lambda)$, we have $n(\lambda')-\stat(T)\geq n(\widetilde{\lambda}')-\stat(\widetilde{T})$ and $n(\lambda')-\tstat(T)\geq n(\widetilde{\lambda}')-\tstat(\widetilde T)$.
\end{enumerate}
\end{proposition}

The analogous statements for inversion and queue-inversion are not true, as illustrated in Table \ref{tab:ineqfailureWDFweights}.

\begin{table}[h]
	\centering
	\setlength{\tabcolsep}{15pt}
	\begin{tabular}{l@{\hspace{15pt}}ccc@{\hspace{15pt}}ccc}
		& $\ytableaushort{4321,32,12}$ & $\ytableaushort{2322,12}$ & $\ytableaushort{1211,342,65}$ & $\ytableaushort{2111,43}$ \\\\
		& $\widehat{\inv}(T)=1$ & $\widehat{\quinv}(T)=5$ & $\inv(T)=4$ & $\quinv(T)=0$\\
		& $\widehat{\inv}(\widetilde{T})=2$ & $\widehat{\quinv}(\widetilde{T})=6$ & $\inv(\widetilde{T})=5$ & $\quinv(\widetilde{T})=1$\\
	\end{tabular}
	\caption{Failure of monotonicity for $\inv$ and $\quinv$. Here $\widehat{\mathrm{stat}}(T)=n(\lambda')-\mathrm{stat}(T)$ if $T$ is of shape $\lambda$ and $\mathrm{stat}\in\{\inv,\quinv\}$.}
	\label{tab:ineqfailureWDFweights}
\end{table}

\section{Proofs of Theorem \ref{WTh} and Theorem \ref{WTh1}}\label{WProof}
For any $a\in\mathbb Z_{>0}$,
define
$$[a]_{q}=1+q+\cdots+q^{a-1}.$$
For $0\leq k\leq n$, define
$${n\brack k}_q = \frac{[n]_q !}{[k]_q ! [n-k]_q !}.$$
Denote the infinite tuple $(x_1, x_2,\dotsc)$ by $X$ and the finite tuple $(x_1, x_2,\dotsc, x_n)$ by $X_n$.
\begin{proposition}{\em \cite[(4.6)]{zbMATH08264760}}
Let $\lambda=(\lambda_{1}\geq \lambda_2\geq\dotsc\geq\lambda_{n}\geq 0)$. For a partition $\mu=(\mu_{1}\geq\mu_{2}\geq\dotsc\geq\mu_{n-1}\geq 0)$, we write $\mu\prec \lambda$ if $\lambda_{i+1}\leq\mu_{i}\leq\lambda_{i}$ for all $1\leq i\leq n-1$. The $q$-Whittaker polynomial $W_{\lambda}$ is uniquely determined by 
\begin{align}\label{branchingRule}
    W_{\lambda}(X_n;q)=\sum_{\mu\prec \lambda}\prod_{i=1}^{n}{\lambda_{i} -\lambda_{i+1} \brack \lambda_i -\mu_i}_{q}x_{n}^{|\lambda|-|\mu|}W_{\mu}(X_{n-1};q),
\end{align} 
with the initial condition 
\begin{equation*}
W_{\lambda}(x_1;q)=
    \begin{cases}
        x_{1}^k&\text{ if }\lambda=(k)\text{ for some }k\geq 0\\
        0&\text{ otherwise.}
    \end{cases}
\end{equation*}
\end{proposition}

\begin{theorem}
    For any partition $\lambda=(\lambda_1,\lambda_2,\dotsc,\lambda_{\ell})$, we have
    $$W_{\lambda}(X;q)=\sum_{T\in\mathrm{CSF}(\lambda)}q^{n(\lambda')-\wt(T)}x^{T}=\sum_{T\in\mathrm{CSF}(\lambda)}q^{n(\lambda')-\wwt(T)}x^{T}.$$
\end{theorem}

\begin{proof}
Define $$\mathcal{W}_{\lambda}(X;q)=\sum_{T\in\mathrm{CSF}(\lambda)}q^{n(\lambda')-\wt(T)}x^{T} \qquad \hbox{and} \qquad \widetilde{\mathcal{W}}_{\lambda}(X;q)=\sum_{T\in\mathrm{CSF}(\lambda)}q^{n(\lambda')-\wwt(T)}x^{T},$$ both thought of as elements of $\mathbb{C}(q)[x_{1},x_{2},\dotsc]$.
We show that $\mathcal{W}_{\lambda}(X;q)$ and $\widetilde{\mathcal{W}}_{\lambda}(X;q)$ satisfy the branching rule \eqref{branchingRule}. Let $\Csf_n(\lambda)\subset \Csf(\lambda)$ contain those elements $T\in\Csf(\lambda)$ whose maximum entry is less than or equal to $n$. When restricted to indeterminates $x_1,x_2,\dotsc,x_n$, the sums in the definition of $\mathcal{W}_{\lambda}$ and $\widetilde{\mathcal{W}}_{\lambda}$ run over elements in $\Csf_{n}(\lambda)$.
Note that
\begin{equation*}
\mathcal{W}_{\lambda}(x_1;q)=\widetilde{\mathcal{W}}_{\lambda}(x_1;q)=
    \begin{cases}
        x_{1}^{k}&\text{ if }\lambda=(k)\text{ for some }k\geq 0\\
        0&\text{ otherwise,}
    \end{cases}
\end{equation*}
which coincides with $W_{\lambda}(X_1;q)$.

     Let $\mu\prec \lambda$. Choose $\lambda_i -\mu_i$ many boxes in the $i$th row of $\lambda$ among the rightmost $\lambda_i -\lambda_{i+1}$ boxes, say with column numbers
    $$\lambda_{i+1}+c^{i}_{1}<\lambda_{i+1}+c^{i}_2<\cdots<\lambda_{i+1}+c^{i}_{\lambda_{i}-\mu_i},$$
    where $1\leq c_{1}^{i}<c^{i}_2<\cdots<c^{i}_{\lambda_i -\mu_i}\leq \lambda_i -\lambda_{i+1}$. Let the arm length of the $j$th chosen box in the $i$th row be denoted by $d^{i}_{j}$.
    Assume that these are the boxes that contain $n$. The overall contribution of those boxes to $\wt(T)$ is given by
    \begin{align}
        &\sum_{T^{n}(b)=n}\coarm(b)=\sum_{i=1}^{\ell}\sum_{j=1}^{\lambda_{i}-\mu_{i}}\lambda_{i+1}+c^{i}_{j}-1
        =\sum_{i=1}^{\ell}(\lambda_{i}-\mu_{i})\lambda_{i+1}+\sum_{j=1}^{\lambda_i -\mu_i}(c^{i}_j-j) +(j-1)
        \nonumber
        \\
        &=\sum_{i=1}^{\ell}(\lambda_{i}-\mu_{i})\lambda_{i+1}+|c^{i}|+\binom{\lambda_i -\mu_i}{2}, 
        \label{eq:sumTncoarm}
    \end{align}
 where $c^{i}$ is the partition $( c^{i}_{\lambda_{i}-\mu_{i}}-(\lambda_{i}-\mu_{i}),\dotsc, c^{i}_{2}-2, c^{i}_1 - 1)$
 inside the rectangle \newline
 $(\lambda_i -\mu_i)\times \bigg((\lambda_i -\lambda_{i+1})-(\lambda_i -\mu_i)\bigg)$. 
The overall contribution of those boxes to $\wwt(T)$ is 
\begin{align}
    &\sum_{T^{(n)}(b)=n}\arm(b)+\lambda_{R_{n}(b)+1}=\sum_{i=1}^{\ell}\sum_{j=1}^{\lambda_{i}-\mu_i}(d^{i}_{j}+\lambda_{i+1})
    \nonumber
    \\
    &=\sum_{i=1}^{\ell}\bigg(\sum_{j=1}^{\lambda_{i}-\mu_i}(d^{i}_{j}-(\lambda_{i}-\mu_{i}-j))+(\lambda_{i}-\mu_{i}-j)\bigg)+(\lambda_i -\mu_i)\lambda_{i+1}
    \nonumber
    \\
    &=\sum_{i=1}^{\ell}|d^i|+\binom{\lambda_i -\mu_i}{2}+(\lambda_i -\mu_i)\lambda_{i+1},
    \label{eq:sumTnarm}
\end{align}
 where $d^i$ is the partition $(d^{i}_{1}-(\lambda_i -\mu_i-1),d^{i}_{2}-(\lambda_i -\mu_i-2),\dotsc, d^{i}_{\lambda_{i}-\mu_{i}})$  inside the rectangle
 $(\lambda_i -\mu_i)\times \bigg((\lambda_i -\lambda_{i+1})-(\lambda_i -\mu_i)\bigg)$. 
 
Conversely, any tuple $$(c^{1},\dotsc,c^{\ell})\in \prod_{i=1}^{\ell}(\lambda_i -\mu_i)\times \big((\lambda_i -\lambda_{i+1})-(\lambda_i -\mu_i)\big)$$ of partitions corresponds to choosing boxes to put $n$ in tableaux $T\in\Csf(\lambda)$, where $n$ is the maximum entry of $T$. 

Let $(\aW, \Wwt(T),A(b))\in\{(\widetilde{\mathcal{W}}, \wwt(T),\arm(b) + \lambda_{R_{n}(b)+1}),(\mathcal{W},\wt(T),\coarm(b))\}$ for any filling $T$ of $\lambda$ and any cell $b\in\lambda$. Then using \eqref{eq:sumTncoarm} and \eqref{eq:sumTnarm} we get
 \begin{align*}
     &\aW_{\lambda}(X_n,q)=q^{n(\lambda')}\sum_{T\in\Csf_{n}(\lambda)}q^{-\Wwt(T)}x^{T}
     =q^{n(\lambda')}\sum_{T\in\Csf_n(\lambda)}q^{-\sum_{T^{n}(b)=n}A(b)} q^{-\Wwt(\widetilde{T})}x^{T}\\
     &=q^{n(\lambda')}\sum_{\mu\prec \lambda}q^{-\sum_{i=1}^{\ell}(\lambda_{i}-\mu_i)\lambda_{i+1}-\binom{\lambda_i -\mu_i}{2}}\cdot \prod_{i=1}^{\ell}{{\lambda_i -\lambda_{i+1}}\brack{\lambda_i -\mu_i}}_{q^{-1}}x_{n}^{|\lambda|-|\mu|}\sum_{T\in\Csf_{n-1}(\mu)}q^{-\Wwt(T)}x^{T}\\
     &=q^{n(\lambda')}\sum_{\mu\prec \lambda}q^{-\sum_{i=1}^{\ell}(\lambda_{i}-\mu_i)\lambda_{i+1}-\binom{\lambda_i -\mu_i}{2}}\cdot\prod_{i=1}^{\ell}{{\lambda_i -\lambda_{i+1}}\brack{\lambda_i -\mu_i}}_{q^{-1}}x_{n}^{|\lambda|-|\mu|}q^{-n(\mu')}\aW_{\mu}(X_{n-1};q),\\
 \end{align*}
where the third equality follows from the following result:
for $m,n\in\mathbb{Z}_{>0}$, we have
\begin{align}\label{generatingFunctionForPartitions}
    \sum_{\lambda}q^{|\lambda|}={n+m\brack m}_{q},
\end{align}
where the sum varies over partitions $\lambda\subset (n^{m})$.

Using the fact that
\begin{equation}\label{qInverse}
    {{n}\brack{k}}_{q^{-1}}=q^{\binom{k}{2}+\binom{n-k}{2}-\binom{n}{2}}{{n}\brack{k}}_q.
\end{equation}
and noting that $${n(\lambda')-n(\mu')-\sum_{i=1}^{\ell}\bigg[(\lambda_{i}-\mu_i)\lambda_{i+1}-\binom{\mu_i-\lambda_{i+1}}{2}+\binom{\lambda_i -\lambda_{i+1}}{2}}\bigg]=0,$$
we have
$$q^{n(\lambda')-n(\mu')-\sum_{i=1}^{\ell}(\lambda_{i}-\mu_i)\lambda_{i+1}-\binom{\lambda_i -\mu_i}{2}}\prod_{i=1}^{\ell}{{\lambda_i -\lambda_{i+1}}\brack{\lambda_i -\mu_i}}_{q^{-1}}=\prod_{i=1}^{\ell}{{\lambda_i -\lambda_{i+1}}\brack{\lambda_i -\mu_i}}_{q}.$$
Therefore
\begin{align*}
    \aW_{\lambda}(X_n;q)=\sum_{\mu\prec\lambda}x_{n}^{|\lambda|-|\mu|}\prod_{i=1}^{\ell}{{\lambda_i -\lambda_{i+1}}\brack{\lambda_i -\mu_i}}_{q}\aW_{\mu}(X_{n-1};q).
\end{align*}
This finishes the proof.
\end{proof}

\begin{example}
    Let $\lambda=(2,2)$. Then from Table \ref{CSFweights}, we have
    $$W_{(2,2)}(q)=m_{(2,2)}+(q+1)m_{(2,1,1)}+(q^{2}+3q+2)m_{(1,1,1,1)}.$$
\begin{table}[h]
\centering

\begin{minipage}[t]{0.48\textwidth}
\centering
\begin{tabular}{|Sc|Sc|Sc|}
\hline
\textbf{$T\in\Csf(2,2)$} & $\wwt(T)$ & $\wt(T)$ \\
\hline
\multicolumn{3}{|c|}{\textbf{Type $(2,1,1)$}} \\
\hline
$\ytableaushort{11,23}$ & 1 & 2\\
\hline
$\ytableaushort{11,32}$ & 2 & 1\\
\hline

\multicolumn{3}{|c|}{\textbf{Type $(2,2)$}} \\
\hline
$\ytableaushort{11,22}$ & 2 & 2\\
\hline
\end{tabular}

\end{minipage}
\hfill
\begin{minipage}[t]{0.48\textwidth}
\centering
\begin{tabular}{|Sc|Sc|Sc|}
\hline
\textbf{$T\in\Csf(2,2)$} & $\wwt(T)$ & $\wt(T)$ \\
\hline
\multicolumn{3}{|c|}{\textbf{Type $(1,1,1,1)$}} \\
\hline
$\ytableaushort{12,34}$ & 0 & 2\\
\hline
$\ytableaushort{21,43}$ & 1 & 1\\
\hline
$\ytableaushort{12,43}$ & 2 & 0\\
\hline
$\ytableaushort{13,24}$ & 1 & 2\\
\hline
$\ytableaushort{31,42}$ & 2 & 1\\
\hline
$\ytableaushort{21,34}$ & 1 & 1\\
\hline
\end{tabular}
\end{minipage}

\caption{$q$-weights of column strict fillings.}
\label{CSFweights}
\end{table}

\end{example}

\section{Proof of Proposition \ref{alternateInterpretationofWT}}\label{statproof}
Recall that we have defined statistics $\qwt$ and $\qwwt$ in Definition \ref{newStat}. Let $T\in \Csf(\lambda)$. In this section, we show that $\qwt(T)$ and $\qwwt(T)$ are equal to $n(\lambda')-\wt(T)$ and $n(\lambda')-\wwt(T)$, respectively, by showing that they satisfy the same recurrence relations.
If $T$ has only $1$'s, then $\lambda$ is a single row. In that case $n(\lambda')-\wt(T)=0=n(\lambda')-\wwt(T)$ and $\qwt(T)=0=\qwwt(T)$.

\begin{figure}[ht]
  \centering
  \begin{tikzpicture}[scale=0.6]
    \foreach \j in {0,...,4} {
      \pgfmathsetmacro{\x}{4*\j}
      \draw (\x,0) rectangle (\x+1,1);
      \draw (\x+1,0) -- (\x+2,0);
      \draw (\x+1,1) -- (\x+2,1);
      \node at (\x+1.5,0.5) {$\cdots$};
      \draw (\x+2,0) rectangle (\x+3,1);
      \draw[decorate, decoration={brace, mirror, amplitude=5pt}]
        (\x,-0.15) -- (\x+3,-0.15)
        node[midway, below=6pt] {$a^{i}_{\j}$};
      \ifnum\j<4
        \draw (\x+3,0) rectangle (\x+4,1);
        \node at (\x+3.5,0.5) {$n$};
      \fi
    }
  \end{tikzpicture}
  \caption{The boxes $b$ in the $i$th row of $\lambda$ such that there is no box below $b$, with $k_i =4$.}
  \label{fig:young-row}
\end{figure}
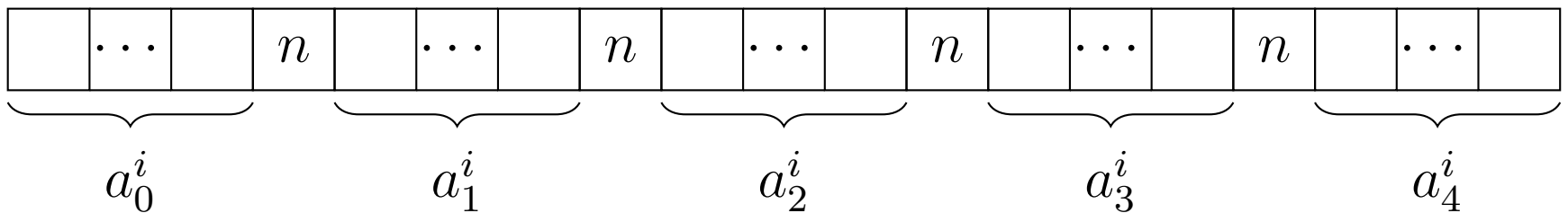

Assume that $\max_{b\in\lambda}T(b)=n$. Then
    $$n(\lambda')-\wt(T)=\sum_{b\in\lambda}\coarm(b;\lambda)-\wt(T)=\sum_{\substack{b\in\lambda\\T(b)\neq n}}\coarm(b;\lambda)-\wt(T^{(n-1)}).$$ Suppose that in the $i$th row of $\lambda$ (see Fig. \ref{fig:young-row}), there are $k_i$ many $n$ and $a^{i}_j$ many boxes between $j$th and $(j+1)$th $n$ ($1\leq j\leq k_i -1$). Assume that there are $a_{k_i}^{i}$ many boxes after the $k_i$th box containing $n$, and $a^{i}_{0}$ many boxes $b'$ strictly to the left of the first box (from the left) containing $n$ such that there is no box below $b'$. Then 
    \begin{align}\label{coarm1}
        \sum_{\substack{b\in\lambda\\T(b)\neq n}}\coarm(b;\lambda)=\sum_{b\in\lambda^{(n-1)}}\coarm(b;\lambda^{(n-1)})+\sum_{i=1}^{\ell}\sum_{j=1}^{k_i}ja^{i}_{j}.
    \end{align}
    On the other hand, the contribution of the $j$th $n$ in the $i$th row of $\lambda$ to $\qwt(T)$ is $\sum_{k\geq j} a^{i}_{k}$, hence the total contribution of all boxes containing $n$ in the $i$th row is $\sum_{j=1}^{k_i}ja_{j}^{i}$. Hence we have the following:
    \begin{align}\label{coarm2}
\qwt(T)=\qwt(T^{(n-1)})+\sum_{i=1}^{\ell}\sum_{j=1}^{k_i}ja^{i}_{j}.
    \end{align}
     Hence, from \eqref{coarm1} and $\eqref{coarm2}$, it follows that
    $$n(\lambda')-\wt(T)=\qwt(T),$$
    thus proving the first equality.

 We also have
    \begin{align}\label{arm0}
        n(\lambda')-\wwt(T)=\sum_{b\in\lambda}\arm(b;\lambda)-\wwt(T)=\sum_{\substack{b\in\lambda\\T(b)\neq n}}\arm(b;\lambda)-\sum_{i=1}^{\ell}k_i\lambda_{i+1}-\wwt(T^{(n-1)}).
    \end{align}
    Now consider the $i$th row of $\lambda$. We have 
    $$\sum_{\substack{R_{n}(b)=i\\T(b)\neq n}}\arm(b;\lambda)=k_{i}\lambda_{i+1}+k_i a^{i}_0+(k_i -1)a^{i}_{1}+\cdots+a^{i}_{k_i -1} + \sum_{R_{n-1}(b)=i}\arm(b;\lambda^{(n-1)}).$$
    Plugging this in \eqref{arm0}, we obtain
    \begin{align}\label{arm1}
        n(\lambda')-\wwt(T)=\sum_{b\in\lambda^{(n-1)}}\arm(b;\lambda^{(n-1)})-\wwt(T^{(n-1)})+\sum_{i=1}^{\ell}\sum_{z=0}^{k_i -1}(k_i -z)a^{i}_{z}.
    \end{align}
    On the other hand, in the $i$th row of $\lambda$, the contribution of the first $n$ to $\qwwt(T)$ is $a^{i}_0$, that of the second $n$ is $a^{i}_{0}+a^{i}_{1}$, and so on. Hence
    \begin{align}\label{arm2}
        \qwwt(T)= \qwwt(T^{(n-1)})+\sum_{i=1}^{\ell}\sum_{z=0}^{k_i -1}(k_i -z)a^{i}_{z}.
    \end{align}
    Hence, recursions \eqref{arm1} and \eqref{arm2} imply that
    $$n(\lambda')-\wwt(T)=\qwwt(T),$$
    which proves the second equality.

\section{Proof of Theorem \ref{HLTh}}\label{HLProof}
Just like in the $q$-Whittaker case, we use the branching rule for $H_{\lambda}(q)$ as described below.
\begin{proposition}{\em \cite[Theorem 3.1]{Lascoux_addingpm1}}\label{HLbranching}
    $H_{\lambda}(q)$ is uniquely determined by 
\begin{align}\label{branchingRuleHL}
    H_{\lambda}(X_n;q)=\sum_{\mu\subset \lambda}q^{\sum_{i=1}^{n}\mu_{i+1}(\lambda_i-\mu_i)}\prod_{i=1}^{n}{\lambda_{i} -\mu_{i+1} \brack \lambda_i -\mu_i}_{q}x_{n}^{|\lambda|-|\mu|}H_{\mu}(X_{n-1};q)
\end{align}
with initial condition
$$H_{\lambda}(x_1;q)=x_{1}^{|\lambda|}.$$
\end{proposition}
Let $\Q_{\lambda}(X;q)=\sum_{T\in \WDF(\lambda)}q^{\stat(T)}x^{T}$ and $\tQ_{\lambda}(X;q)=\sum_{T\in \WDF(\lambda)}q^{\tstat(T)}x^{T}$. We show that both $\Q_{\lambda}(X_n;q)$ and $\tQ_{\lambda}(X_n;q)$ satisfy the branching rule in Proposition~\ref{HLbranching}. We proceed by induction on the number of indeterminates. It is clear that
$$\Q_{\lambda}(x_1;q)=\tQ_{\lambda}(x_1;q)=x_1^{|\lambda|}.$$
Let $\WDF_{[i,j]}(\lambda)\subset \WDF(\lambda)$ denote the set of those fillings whose entries lie in the interval $[i,j]$, $i\leq j$. 
For a given $T\in \WDF_{[1,n]}(\lambda)$, we calculate the contribution of the $1$'s in the $i$th row $R_i$ of $T$ to $\stat_n(T)$ and $\tstat_n(T)$. Suppose that there are $\lambda_i - \mu_i$ many $1$'s in the $i$th row.
\begin{enumerate}
    \item Let $b^{i}_j$ (resp. $\widetilde{b}^{i}_j$) denote the number of boxes $b$ to the left (resp. right) of the $j$th $1$ in the $i$th row such that $T(b)>1$ and $T(\text{down}(b))=1$, or $\text{down}(b)$ doesn't exist (here $\text{down}(b)$ denotes the cell right below $b$).
    \item If $b'$ is a cell in the $i$th row such that $T(b')$ and $T(\text{down}(b'))$ both are greater than $1$ then $b'$ can possibly Inv-attack (resp. Quinv-attack) the boxes to its right (resp. left) and $\text{down}(b')$ can possibly Inv-attack (resp. Quinv-attack) boxes to the left (resp. right) of $b'$. Hence, the collective contribution of $b'$ and $\text{down}(b')$ in both cases is $\lambda_i -\mu_i$. Since the number of such pairs is $\mu_{i+1}$, total contribution of such pairs to both $\stat$ and $\tstat$ is $\mu_{i+1}(\lambda_{i}-\mu_{i})$. 
\end{enumerate} 

Let $(a,\Stat,c^{i}_{j})\in\{(1,\stat,b^{i}_{\lambda_i -\mu_i +1 -j}),(2,\tstat,\widetilde{b}^{i}_{j})\}$. Then we have
$$\Stat_{n}(T)=\sum_{i=1}^{\ell}\bigg(\mu_{i+1}(\lambda_{i}-\mu_i)+\sum_{j\geq 1}c^{i}_{j}\bigg).$$
Since $\mu_{i}$ is the number of boxes $b$ in $i$th row with $T(b)>1$, $\mu_{i}-\mu_{i+1}$ is the number of boxes $b$ in the $i$th row with $T(b)>1$ and $T(\text{down}(b))=1$ or $T(\text{down}(b))$ does not exist. Therefore
$$0\leq c^{i}_{j}\leq \mu_i -\mu_{i+1}.$$
In other words,
the partition $c^{i}=(c^{i}_1,\dotsc c^{i}_{\lambda_i -\mu_i})$ is inside $(\lambda_i- \mu_i)\times(\mu_i -\mu_{i+1})$. 
Then we have
\begin{align*}
    &\QQ_{\lambda}(X_n;q)=\sum_{T\in \WDF_{[1,n]}(\lambda)}q^{\Stat(T)}x^{T}
    =\sum_{T\in \WDF_{[1,n]}(\lambda)}q^{\Stat_{n}(T)+\Stat({^{(n-1)}T})}x^{T}\\
    &=\sum_{\substack{\mu\subset \lambda\\ c}}q^{\sum_{i=1}^{\ell}\mu_{i+1}(\lambda_{i}-\mu_{i})+ |c^{i}|}x_{1}^{|\lambda|-|\mu|}\sum_{\widetilde{T}\in\WDF_{[2,n]}(\mu)}q^{\Stat(\widetilde{T})}x^{\widetilde{T}},
\end{align*}
where $c$ in the third sum varies over the sequences of partitions $\{c^{i}\}_{i=1}^{\ell}$ satisfying \newline $c^{i}\subset(\lambda_i -\mu_i)\times (\mu_i -\mu_{i+1})$.
Using \eqref{generatingFunctionForPartitions}, we have
\begin{align*}\label{calc1}
    \QQ_{\lambda}(X_n;q)&=\sum_{\mu\subset \lambda}q^{\sum_{i=1}^{\ell}\mu_{i+1}(\lambda_{i}-\mu_{i})}\prod_{i=1}^{\ell}{{\lambda_i -\mu_{i+1}}\brack{\lambda_i - \mu_i}}_{q}x_{1}^{|\lambda|-|\mu|}\sum_{\widetilde{T}\in\WDF_{[2,n]}(\mu)}q^{\Stat(\widetilde{T})}x^{\widetilde{T}}\\
    &=\sum_{\mu\subset \lambda}q^{\sum_{i=1}^{\ell}\mu_{i+1}(\lambda_{i}-\mu_{i})}\prod_{i=1}^{\ell}{{\lambda_i -\mu_{i+1}}\brack{\lambda_i - \mu_i}}_{q}x_{1}^{|\lambda|-|\mu|}\QQ_{\mu}(x_{2},x_{3},\dotsc,x_{n};q),   
\end{align*}
which is equivalent to \eqref{branchingRuleHL} by the symmetry of Hall--Littlewood polynomials.
This proves the theorem.
\begin{example}
    Let $\lambda=(2,1)$. Then from Table \ref{WDFweights}, we have
    $$H_{(2,1)}(q)=(2q+1)m_{(1,1,1)}+(q+1)m_{(2,1)}+m_{(3)}.$$





\begin{table}[h]
	\centering
	\setlength{\tabcolsep}{13pt}
	\begin{tabular}{l@{\hspace{13pt}}ccc@{\hspace{13pt}}ccc}
		& $\ytableaushort{23,1}$ & $\ytableaushort{32,1}$ & $\ytableaushort{31,2}$ & $\ytableaushort{12,1}$ & $\ytableaushort{21,1}$ & $\ytableaushort{11,1}$\\
		$\stat(T):$ & $0$ & $1$ & $1$ & $0$ & $1$ & $0$ \\
		$\tstat(T):$ & $1$ & $0$ & $1$ & $1$ & $0$ & $0$\\
	\end{tabular}
	\caption{Recursive inv and quinv for weakly decreasing fillings.}
	\label{WDFweights}
\end{table}
\end{example}

\section{Counting points in varieties over a finite field}\label{finiteFields}
One can also obtain $q$-Whittaker and Hall--Littlewood functions by counting points of certain varieties over finite fields as follows. Let $K$ be an arbitrary field. Let $\lambda$ be any partition of $d$ and $\alpha=(\alpha_1,\alpha_2,\dotsc,\alpha_n)$ be any weak composition of $d$. Let $N_{\lambda}$ be a nilpotent operator on $K^d$ with transposed Jordan type $\lambda$. Let $$F_{\alpha}=\{\{0\}=V_0\subset V_1\subset\cdots\subset V_{n-1}\subset V_n=K^d \,|\, \dim V_k/V_{k-1} = \alpha_k \text{ for } 1 \leq k \leq n \}$$ be the flag variety of type $\alpha$. Then the Spaltenstein variety $X^{\lambda}_{\alpha}$ and the Steinberg variety $Y^{\lambda}_{\alpha}$ are defined by
$$X^{\lambda}_{\alpha}=\{F\in F_{\alpha}\mid N_{\lambda}V_i\subset V_{i-1}\text{ for all }i\}$$
and 
$$Y^{\lambda}_{\alpha}=\{F\in F_{\alpha}\mid N_{\lambda}V_i\subset V_{i}\text{ for all }i\}.$$
Then we have the following theorem over finite fields.

\begin{theorem}\label{countingPoints}
Let $\alpha=(\alpha_1,\alpha_2,\dotsc,\alpha_n)$ be any weak composition of $d$. 
\begin{enumerate}
\item{\em \cite[Theorem 1.4]{KarpThomas}} The coefficient of $x^{\alpha}$ in $W_{\lambda}(X;q)$ is given by
$$q^{n(\lambda')-n(\alpha')}\# X^{\lambda}_{\alpha}(\mathbb{F}_{1/q}),$$
where $n(\alpha')=\sum_{i=1}^{n}\binom{\alpha_i}{2}$ and $1/q$ is a power of a prime.
\item {\em \cite[Corollary 2.13]{Mellit}} The coefficient of $x^{\alpha}$ in $H_{\lambda}(q)$ is given by $\#Y^{\lambda}_{\alpha}(\mathbb{F}_{q})$, where $q$ is a power of a prime.
\end{enumerate}
\end{theorem}

\subsection{$q$-Whittaker}\label{finiteFieldsW}One can prove Theorem \ref{WTh} using the affine paving $\{C_{T}\}_{T\in\Csf(\lambda,\alpha)}$ of the Spaltenstein variety introduced by Brundan and Ostrik \cite{BrundanOstrik}. Here, $\Csf(\lambda,\alpha)\subset\Csf(\lambda)$ consists of $T\in\Csf(\lambda)$ such that for all $i\geq 1$, the number of times $i$ appears in $T$ is $\alpha_i$. If the column numbers of $T$ containing $n$ are $c_1,c_2,\dotsc,c_{\alpha_{n}}$, the dimension of $C_T$ is given by \cite[(2.5)]{BrundanOstrik}.
\begin{align*}
    &\mathrm{dim}(C_T)=\bigg(\sum_{i=1}^{\alpha_n}c_i -i\bigg) + \mathrm{dim}(C_{\widetilde T})
    =\bigg(\sum_{i=1}^{\alpha_n}(c_i -1) -(i-1)\bigg) + \mathrm{dim}(C_{\widetilde T})\\
    &=\bigg(\sum_{i=1}^{\alpha_n}c_i -1\bigg)- \binom{\alpha_{n}}{2} + \mathrm{dim}(C_{\widetilde T})=\bigg(\sum_{\substack{b\in\lambda\\T(b)=n}}\coarm(b)\bigg)-\binom{\alpha_n}{2}+\dim(C_{\widetilde T}).
\end{align*}
By induction, we have
$$\mathrm{dim}(C_T)=\wt(T)-n(\alpha').$$
Plugging $\# X^{\lambda}_{\alpha}(\mathbb F_{1/q})=\sum_{T\in\Csf(\lambda,\alpha)}\#C_T(\mathbb{F}_{1/q})=\sum_{T\in\Csf(\lambda,\alpha)}q^{n(\alpha')-\wt(T)}$ in Theorem~\ref{countingPoints} gives the required equality. We do not know any affine paving of the Spaltenstein variety whose cell dimensions correspond to the $\wwt$ statistic. 

\subsection{Hall--Littlewood}\label{finiteFieldsHL} While reading the paper of Shimomura \cite{Shimomura}, we discovered that both $\inv$ and $\quinv$ for Hall-Littlewood functions were already discovered there in 1980. Shimomura constructs two recursively defined affine pavings for $Y^{\lambda}_{\alpha}$, for the Grassmannian case the dimensions of these pavings coincide with $\inv$ and $\quinv$ (see Lemma~\ref{Grassmanian}). Thus, finally we are able to show that the dimensions of the affine pavings are $\stat$ and $\tstat$. We recall these pavings and these equalities in this section.


Let $N_{\lambda}$ be any nilpotent operator on $V=K^d$ of transposed Jordan type $\lambda$.
Let $\{w_{i,j_i}\mid 1\leq j_i\leq \lambda_{\ell-i+1}\}$ be a basis of $V$ satisfying the following:
$$N_{\lambda}w_{i,j}=w_{i+1,j},\qquad\text{ and }\qquad N_{\lambda}w_{\ell j}=0.$$ One associates these basis elements to the boxes of the Young diagram of $\lambda$ in a unique way, and the action of $N_{\lambda}$ on the basis elements is given by an upward shift, as depicted in the following figure.

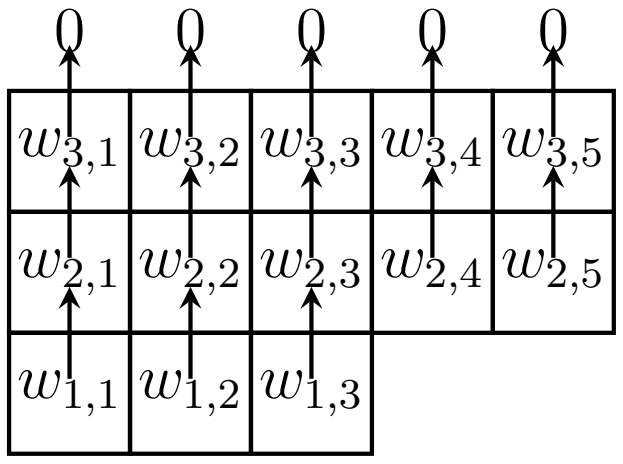
\begin{figure}[htbp]
\centering
\begin{tikzpicture}[scale=0.8, thick, >=stealth]

\foreach \i/\len in {1/5,2/5,3/3} {
    \foreach \j in {1,...,\len} {
        \draw (\j-1,1-\i) rectangle (\j,2-\i);
        \pgfmathtruncatemacro{\r}{4-\i}
        \node at (\j-0.5,1.5-\i) {$w_{\r,\j}$};
    }
}

\foreach \j in {1,...,5} {
    \node at (\j-0.5,1.5) {$0$};
}

\foreach \j in {1,...,5} {
    \draw[->] (\j-0.5,0.5+0.12) -- (\j-0.5,1.5-0.12);
}

\foreach \i/\len in {2/5,3/3} {
    \foreach \j in {1,...,\len} {
        \draw[->]
            (\j-0.5,1.5-\i+0.12)
            --
            (\j-0.5,2.5-\i-0.12);
    }
}

\end{tikzpicture}
\caption{The action of $N_{\lambda}$ is given by upward arrows.}
\end{figure}
For $k\in\mathbb{N}$, let $L_{k}(N)$ denote the set of mappings 
$l:[\ell]\to 2^{\mathbb{N}}$
such that $$l(i)\subset [\lambda_{\ell-i+1}], \qquad l(i)\cap l(j)=\emptyset \hbox{ for } i\neq j, \qquad \hbox{ and } \qquad \sum_{i=1}^{\ell}(\ell-i+1)\cdot \#l(i)=k.$$ We can think that $l$ gives rise to a shading of certain boxes $M_l$ of $\lambda$ such that if a box is shaded then all the boxes above it in the same column are also shaded, and $l$ gives the shaded boxes in the lowest row of each column. The third condition for $l \in L_k(N)$ says that the number of shaded boxes is $k$, see Example \ref{ex:boxShading}. More precisely, if 
$$l(i)=\{l(i)_{1},l(i)_2,\dotsc,l(i)_{d(i)}\},$$
where $l(i)_{1}<l(i)_2<\dotsc<l(i)_{d(i)}$, 
let 
$$M_l = \{N_{\lambda}^{h}w_{il(i)_{m}}\mid 1\leq i\leq \ell,\, 1\leq m\leq d(i),\, 0\leq h\leq \ell-i\}.$$ Let us call the boxes $l(i)_{j}$ ($1\leq i\leq \ell$, $1\leq j\leq d(i)$) \textit{special}, and each box in $M_l$ \textit{shaded}. In particular, special boxes are shaded.
Let
$$V_l=\mathrm{span}\text{-}\{w_{ij}\mid w_{ij}\in M_l\}.$$
Then $V_l$ is an $N_{\lambda}$-stable subspace of $V$. Let $\alpha=(\alpha_1,\alpha_2,\dotsc,\alpha_n)$ be a weak composition of $d$. Without loss of generality, assume that $\alpha_i\neq 0$ for all $i\in[n]$. Let $\widetilde{\alpha}=(\alpha_1,\alpha_2,\dotsc,\alpha_{n-1})$ and define $$(Y^{\lambda}_{\alpha})_l=\{(V_i)_i\in \mathcal{F}_{\widetilde{\alpha}}(V_l)\mid \widetilde{N}_{\lambda}V_i\subset V_i\},$$ where $\widetilde{N}_{\lambda}=N_{\lambda}|_{V_l}$. For $i\in[n]$, let $k_i =\alpha_1+\alpha_2+\cdots+\alpha_i$.
Shimomura \cite{Shimomura} shows that for $l\in L_{k_{n-1}} (N_{\lambda})$, there exist affine spaces $T_l$ and $T'_l$ such that $Y^{\lambda}_{\alpha}$ has the following recursive decompositions 
$$Y^{\lambda}_{\alpha}=\bigsqcup_{l\in L_{k_{n-1}}(N)}T_l \times (Y^{\lambda}_{\alpha})_{l}\qquad \text{ and }\qquad Y^{\lambda}_{\alpha}=\bigsqcup_{l\in L_{k_{n-1}}(N)}T'_l \times (Y^{\lambda}_{\alpha})_{l}.$$
The dimensions of $T_l$ and $T'_l$ are, respectively, given by 
\begin{align*}
    n(l)&= \sum_{i=1}^{\ell}\sum_{m=1}^{d(i)} \bigg( l(i)_{m}-\#\{1\leq j\leq l(i)_m \mid j\in\bigcup_{1\leq s\leq i}l(s)\}
    \\
    &\qquad\qquad\qquad+\#\{w_{pq}\not\in M_l\mid p\geq i+1\}\bigg)
\end{align*}
and 
\begin{align*}
n'(l) &= \sum_{i=1}^{\ell}\sum_{m=1}^{d(i)}\bigg(\lambda_{\ell-i+1} -l(i)_m - \#\{l(i)_m< j\leq \lambda_{\ell-i+1}\mid j\in\bigcup_{1\leq s\leq i}l(s)\}
\\
&\qquad \qquad \qquad +\#\{w_{pq}\not\in M_l\mid p\geq i+1\}\bigg).
\end{align*}
\begin{example}\label{ex:boxShading}
Let $k=6$ and $\lambda=(5,3,2)$. Let $l(1)=\emptyset, l(2)=\{2,3\}$ and $l(3)=\{1,5\}$. Then in the following figure, the special cells are circled, and the green cells are the shaded boxes which constitute the set $M_l$. 

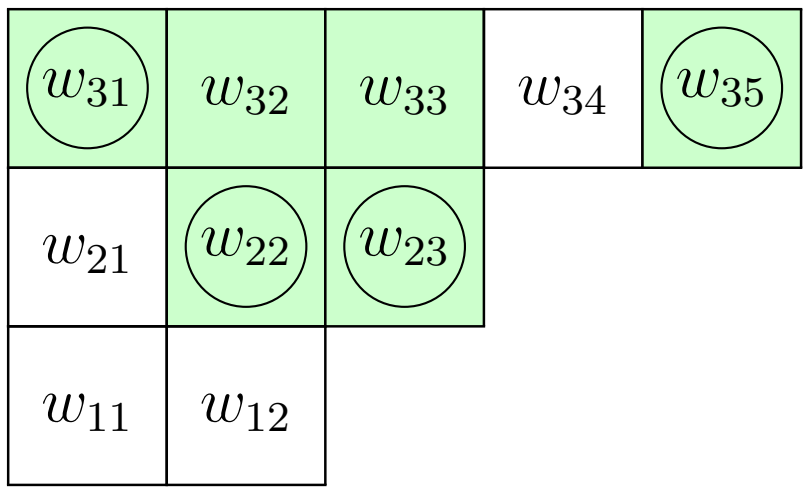
\ytableausetup{boxsize=2.5em}
\[
\ytableaushort{{*(green!20)\circled{w_{31}}}{*(green!20)w_{32}}{*(green!20)w_{33}}{w_{34}}{*(green!20)\circled{w_{35}}},{w_{21}}{*(green!20)\circled{w_{22}}}{*(green!20)\circled{w_{23}}},{w_{11}}{w_{12}}}
\]
\ytableausetup{boxsize=normal} 
Then $n(l)=5$ and $n'(l)=3$.
\end{example}
It follows that in both cases, the affine cells are indexed by tuples $(l_1,l_2,l_3,\dotsc,l_{n-1})$ where $l_1\in L_{k_{n-1}}(N_{\lambda})$, $l_2 \in L_{k_{n-2}}(\widetilde{N}_{\lambda})$ ($\widetilde{N}_{\lambda}=N_{\lambda}|_{V_{l_1}}$), $l_3 \in L_{k_{n-3}}(\widetilde{\widetilde{N}}_{\lambda})$ ($\widetilde{\widetilde{N}}_{\lambda}=\widetilde{N}_{\lambda}|_{(V_{l_1})_{l_2}}$), and so on. Let this indexing set be denoted by $L$.

For any composition $\beta$, let $\WDF(\lambda,\beta)\subset\WDF(\lambda)$ be the set of $T\in\WDF(\lambda)$ such that for all $i\geq 1$, the number of times $i$ appears in $T$ is $\beta_i$. Let $\alpha^{\mathrm{rev}}=(\alpha_n,\alpha_{n-1},\dotsc,\alpha_1)$. Define the map $\phi: L \to \WDF(\lambda,\alpha^{\mathrm{rev}})$ as follows: given $l=(l_1,l_2,\dotsc,l_{n-1})\in L$, construct the filling $\phi(l)$ by placing $1$ in the unshaded boxes of $\lambda$, where the shading is determined by $l_1$; then placing $2$ in the unshaded boxes of $\widetilde \lambda$ determined by $l_2$; after placing $n-1$, place $n$ in the remaining $\alpha_1$ boxes. The map $\phi$ is a bijection. 
Via this bijection, let $\mathcal T_T$ denote the cell indexed by $T\in\WDF(\lambda,\alpha^{\mathrm{rev}})$.
\begin{lemma}\label{Grassmanian}
    Let $l\in L_k(N_{\lambda})$. Then $n(l)=\tstat(\phi(l))=\quinv(\phi(l))$ and $n'(l)=\stat(\phi(l))=\inv(\phi(l))$.
\end{lemma}
\begin{proof}
If $l\in L_{k}(N_{\lambda})$, $\phi(l)$ has entries only $1$ and $2$. Corresponding to the special shaded box $l(i)_m$, the number $l(i)_{m}-\#\{1\leq j\leq l(i)_m \mid j\in\cup_{1\leq s\leq i}l(s)\}$ counts the number of unshaded boxes to the left of $l(i)_m$. Similarly, corresponding to the special shaded box $l(i)_m$, the number $\lambda_{\ell-i+1} -l(i)_m - \#\{l(i)_m< j\leq \lambda_{\ell-i+1}\mid j\in\bigcup_{1\leq s\leq i}l(s)\}$ counts the number of unshaded boxes to the right of $l(i)_m$.
Let $S(l(i)_m)$ denote the set of all shaded boxes above $l(i)_m$ in the same column. The term $\#\{w_{pq}\not\in M_l\mid p\geq i+1\}$ is equal to the number of all the unshaded boxes to the left (resp. right) of $a$ and to the right (resp. left) of $\up(a)$ for all $a\in S(l(i)_m)$, along with the number of unshaded boxes to the right (resp. left) of $\up(l(i)_m)$. This proves the lemma.
\end{proof}

 Then the dimensions of $\mathcal{T}_T$ and $\mathcal{T}'_T$ are given by
$$\mathrm{dim}(\mathcal{T}_T)=\tstat_{n}(T)+\mathrm{dim}(\mathcal{T}_{\widetilde{T}})$$
and 
$\mathrm{dim}(\mathcal{T}'_T)=\stat_{n}(T)+\mathrm{dim}(\mathcal{T}'_{\widetilde{T}}).$
By induction, we obtain
$$\mathrm{dim}(\mathcal{T}_T)=\sum_{i=1}^{n}\tstat_{i}(T)=\tstat(T)\text{ and }\mathrm{dim}(\mathcal{T}'_T)=\sum_{i=1}^{n}\stat_{i}(T)=\stat(T).$$
Also note that $\#\WDF(\lambda,\alpha)=\#\WDF(\lambda,\alpha^{\mathrm{rev}})$ by the symmetry of $H_{\lambda}(q)$ and Theorem~\ref{countingPoints}. Plugging $$\#Y^{\lambda}_{\alpha}(\mathbb{F}_q)=\sum_{T\in\WDF(\lambda,\alpha^{\mathrm{rev}})}\#\mathcal{T}_{T}(\mathbb{F}_q)=\sum_{T\in\WDF(\lambda,\alpha^{\mathrm{rev}})}q^{\tstat(T)}=\sum_{T\in\WDF(\lambda,\alpha)}q^{\tstat(T)}$$ and $$\#Y^{\lambda}_{\alpha}(\mathbb{F}_{q})=\sum_{T\in\WDF(\lambda,\alpha^{\mathrm{rev}})}\#\mathcal{T}'_{T}(\mathbb{F}_{q})=\sum_{T\in\WDF(\lambda,\alpha^{\mathrm{rev}})}q^{\stat(T)}=\sum_{T\in\WDF(\lambda,\alpha)}q^{\stat(T)}$$ in Theorem \ref{countingPoints}, we obtain Theorem \ref{HLTh}. 

\section{Proof of Proposition \ref{monotonicity}}
Let $n\geq 1$ and $T\in\Csf_{n+1}(\lambda)$. Assume that the maximum entry in $T$ is $n+1$. Let $\widetilde{T}=T^{(n)}$ and $\widetilde{\lambda}=\text{shape}(\widetilde{T})$. Let the length of $\lambda$ be $\ell$.
Assume that there are $k_{i}$ many $(n+1)$'s in $i$th row of $\lambda$. Note that $k_{i}\leq \lambda_{i}-\lambda_{i+1}$ for all $i\in [\ell]$, where $\lambda_{\ell+1}:=0$. We have $n(\lambda')=\sum_{b\in \lambda}\coarm(b;\lambda)=\sum_{b\in \widetilde{\lambda}}\coarm(b;\widetilde\lambda)+ \sum_{p=1}^{\ell}\sum_{j=1}^{k_{p}} (\lambda_{p}-j).$
Then $$n(\lambda')=\sum_{b\in \widetilde{\lambda}} \coarm(b;\widetilde\lambda) + \sum_{p=1}^{\ell}\sum_{j=1}^{k_{p}} (\lambda_{p}-j).$$
Now $$\sum_{\substack{b\in \lambda\\T(b)=n+1}}\coarm(b;\lambda)\leq \sum_{p=1}^{\ell}\sum_{j=1}^{k_{p}} (\lambda_{p}-j),$$ where the right-hand expression is the sum of coarm lengths of boxes in $\lambda$ containing $n+1$ if these boxes occupy the rightmost $k_i$ many positions in the $i$th row, for all $i\in[\ell]$.
Therefore,
    \begin{align*}
        &n(\lambda')-\wt(T)\\
        \geq & \sum_{b\in \widetilde{\lambda}} \coarm(b;\widetilde\lambda) + \sum_{p=1}^{\ell}\sum_{j=1}^{k_{p}} (\lambda_{p}-j)
        -\bigg(\sum_{i=1}^{n}\sum_{\substack{b\in \lambda^{(i)}\\T^{(i)}(b)=i}} \coarm(b;\lambda^{(i)}) + \sum_{p=1}^{\ell}\sum_{j=1}^{k_{p}} (\lambda_{p}-j)\bigg)\\
        = & \sum_{b\in \widetilde{\lambda}} \coarm(b;\widetilde\lambda) - \sum_{i=1}^{n}\sum_{\substack{b\in \lambda^{(i)}\\T^{(i)}(b)=i}} \coarm(b;\lambda^{(i)})= n(\widetilde{\lambda}')-\wt(\widetilde{T}).
    \end{align*}
Now we show the inequality for $n(\lambda')-\wwt(T)$. We have $$n(\lambda')=\sum_{b\in \lambda}\arm(b;\lambda)=\sum_{b\in \widetilde{\lambda}}\arm(b;\widetilde\lambda)+ \sum_{i=1}^{\ell}\bigg((\lambda_i - k_i)k_i + \binom{k_i}{2}\bigg).$$ 
Recall that
\begin{align*}
    \wwt(T)= \sum_{i=1}^{n+1}\bigg(\sum_{\substack{b\in \lambda^{(i)}\\T^{(i)}(b)=i}} \arm(b;\lambda^{(i)})+\lambda^{(i)}_{R_{i}(b)+1}\bigg) 
\end{align*}

\noindent
The contribution coming from $(n+1)'$s in $\wwt(T)$ is
\begin{align*}
   \sum_{\substack{b\in\lambda\\T(b)=n+1}}(\arm(b;\lambda)+\lambda_{R_{n+1}(b)+1})&\leq \sum_{i=1}^{\ell}\sum_{j=0}^{k_i-1}(\lambda_i -\lambda_{i+1}-k_{i}+j)
        + \sum_{i=1}^{\ell}\lambda_{i+1}k_i
    \\
    &= \sum_{i=1}^{\ell}k_{i}(\lambda_i -\lambda_{i+1}-k_{i}) + \sum_{i=1}^{\ell}\binom{k_i}{2} + \sum_{i=1}^{\ell}\lambda_{i+1}k_i,
\end{align*}
where the right-hand expression is the contribution of the leftmost $k_i$ many boxes $b$ in the $i$th row of $\lambda$ such that $\text{down}(b)$ does not exist, for all $i\in [\ell]$.
By calculating the difference from the contribution of $(n+1)'$s we get
\begin{align*} 
        &n(\lambda')-\wwt(T) - n(\widetilde{\lambda}')+\wwt(\widetilde{T})
        \\
        &\geq \sum_{i=1}^{\ell}(\lambda_i - k_i)k_i + \binom{k_i}{2} -\sum_{i=1}^{\ell}k_{i}(\lambda_i -\lambda_{i+1}-k_{i}) -\sum_{i=1}^{\ell}\binom{k_i}{2}
        - \sum_{i=1}^{\ell}\lambda_{i+1}k_i\\
        &= 0.
    \end{align*}
Finally, we show the inequalities for $n(\lambda')-\stat$ and $n(\lambda')-\tstat$. Assume that the maximum entry of $T\in\WDF(\lambda)$ is $n$. Suppose the shape of $\widetilde T$ is $\widetilde{\lambda}$. It is enough to show that
\begin{align*}
    &n(\lambda')-n(\widetilde\lambda')\geq max\{\stat_{n}(T), \tstat_{n}(T)\}\\
    \text{or, } & \sum_{b\in\lambda/\widetilde{\lambda}}\coarm_{\lambda}(b)\geq max\{\stat_{n}(T), \tstat_{n}(T)\}
\end{align*}
Let $b_1,b_2,\dotsc,b_{\lambda_i-\widetilde{\lambda}_i}$ be the boxes in the $i$th row containing $1$. Then the contribution of $b_k$ to both $\stat_n(T)$ and $\tstat_n(T)$ is 
less than or equal to $\widetilde{\lambda}_i$. Total contribution from all these $(\lambda_i-\widetilde{\lambda}_i)$ many boxes is less than or equal to 
$$(\lambda_{i}-\widetilde{\lambda}_{i})\widetilde{\lambda}_{i} \leq\sum_{b\text{ in  }ith\text{ row of }\lambda/\widetilde{\lambda}}\coarm_{\lambda}(b).$$
Summing over every row of $\lambda/\widetilde{\lambda}$, we obtain the required inequalities. This finishes the proof.

The following corollary is an immediate consequence of the proposition.

\begin{corollary}
\begin{enumerate}
    \item  For any $T\in\Csf(\lambda)$, we have $n(\lambda')-\wt(T)\geq 0$ and $n(\lambda')-\wwt(T)\geq 0$.
    \item  For any $T\in\WDF(\lambda)$, we have $n(\lambda')-\stat(T)\geq 0$ and $n(\lambda')-\tstat(T)\geq 0$.
\end{enumerate}
   
\end{corollary}

\section{Further comments}\label{furthercomments}
    Consider the following recursive versions of inversion and queue-inversion on $\Csf(\lambda)$: let $\stat^{\Csf} = \sum_{k=1}^{n}\stat^{\Csf}_k$ and $\tstat^{\Csf} = \sum_{k=1}^{n}\tstat^{\Csf}_k$ where $\stat_k^{\Csf}(T)$ (resp. $\tstat_k^{\Csf}(T)$) denotes the number of Inv (resp. Quinv) pairs $(b,b')$ in $T^{(k)}$ satisfying $T^{(k)}(b)=k$. Let $f_{\lambda}=\sum_{T\in\Csf(\lambda)}q^{\stat^{\Csf}(T)}x^{T}$ and $\tilde f_{\lambda}=\sum_{T\in\Csf(\lambda)}q^{\tstat^{\Csf}(T)}x^{T}$. The coefficient of $x_1^2 x_2^2 x_3$ in $f_{(3,2)}$ is $2q^2 +3q$, while that of $x_1^2 x_2 x_3^2$ is $q^3 +q^2 +3q$; the coefficient of $x_1^3 x_2^2 x_3$ in $\tilde f_{(3,3)}$ is $3q^5$, while that of $x_1 x_2^2 x_3^3$ is $q^3+q^4+q^5$. Hence $\stat^{\Csf}$ and $\tstat^{\Csf}$ or their translates do not produce symmetric functions.

    One can also try to define recursive statistics using Inv and Quinv triples \cite{HHL,AMM}. We briefly recall the definitions here for fillings in $\Csf(\lambda)$. An \textit{Inversion triple} of $T\in \Csf(\lambda)$ is a triple $(x,y,z)$ of boxes in $\lambda$ with $z$ strictly to the right of $x$ in the same row, $\up(x)=y$, and $T(y)<T(z)<T(x)$. When $\up(x)$ does not exist, define $T(y)=-\infty$. A \textit{Queue-inversion triple} of $T\in\Csf(\lambda)$ is a triple $(x,y,z)$ of boxes in $\lambda$ such that $z$ is strictly to the right of $x$ in the same row, $y=\text{down}(x)$, and $T(x)<T(z)<T(y)$. If $\text{down}(x)$ does not exist, define $T(y)=\infty$.

    Then a few possible ways to construct recursive Inversion-triples statistics are as follows:
    \begin{enumerate}
        \item count all inversion triples in $T^{(k)}$ and take the sum of contributions from all the steps,
        \item count all inversion triples of $T^{(k)}$ with one of the coordinates being the maximum entry of $T^{(k)}$ and take the sum of contributions from all the steps,
        \item count all inversion triples in $T^{(k)}$ with none of the coordinates being the maximum entry of $T^{(k)}$ and take the sum of contributions from all the steps.
    \end{enumerate}
      Let the respective statistics be $\stat^{\mathrm{CSF}}_{\mathrm{all}}$, $\stat^{\mathrm{CSF}}_{\mathrm{Max}}$ and $\stat^{\mathrm{CSF}}_{\mathrm{notMax}}$. Similarly, define statistics $\tstat^{\mathrm{CSF}}_{\mathrm{all}}$, $\tstat^{\mathrm{CSF}}_{\mathrm{Max}}$ and $\tstat^{\mathrm{CSF}}_{\mathrm{notMax}}$ with Quinv triples. Let $\tstat^{\mathrm{CSF}}_{\mathrm{Max}'}$ count all Queue-inversion triples $(x,y,z)$ of $T^{(k)}$ with $T^{(k)}(y)=k$ and take the sum of contributions from all the steps. Then the corresponding functions are not symmetric in general as seen in Table \ref{tab:triples-32}.
\begin{table}[ht]
\centering
\renewcommand{\arraystretch}{1.25}
\setlength{\tabcolsep}{5pt}
\begin{tabular}{lll}
\toprule
Statistic & Coefficient of $x^{(1,2,1,1)}$ & Coefficient of $x^{(2,1,1,1)}$ \\
\midrule
$\stat^{\mathrm{CSF}}_{\mathrm{all}}$   & $q^7+q^6+3q^3+3q^2+q+3$      & $2q^6+q^5+2q^3+2q^2+2q+3$   \\
$\stat^{\mathrm{CSF}}_{\mathrm{Max}}$   & $q^3+2q^2+4q+5$              & $q^3+2q^2+6q+3$             \\
$\stat^{\mathrm{CSF}}_{\mathrm{notMax}}$ & $2q^4+3q^2+4q+3$             & $q^4+2q^3+2q^2+2q+5$        \\
\midrule
$\tstat^{\mathrm{CSF}}_{\mathrm{all}}$   & $q^7+q^5+2q^4+q^3+2q^2+2q+3$ & $q^7+q^6+q^4+q^3+3q^2+3q+2$ \\
$\tstat^{\mathrm{CSF}}_{\mathrm{Max}}$   & $q^5+q^4+3q^3+q^2+3q+3$      & $q^5+q^4+2q^3+2q^2+4q+2$    \\
$\tstat^{\mathrm{CSF}}_{\mathrm{Max}'}$   & $3q^2 +3q+6$      & $2q^2 +5q+5$    \\
$\tstat^{\mathrm{CSF}}_{\mathrm{notMax}}$ & $q^2+4q+7$                   & $2q^2+2q+8$                 \\
\bottomrule
\end{tabular}
\caption{Coefficients of $x^{(1,2,1,1)}$ and $x^{(2,1,1,1)}$, where $\lambda=(3,2)$.}
\label{tab:triples-32}
\end{table}

\section*{AI disclosure}
The SageMath code used for the verification of the statements in the paper was initially generated by Google Gemini 3.1 Pro and Claude Opus 5.5, and was subsequently tested and modified by the authors. Google Gemini 3.1 Pro and Claude Opus 5.5 were used to check grammar and fix typos. No AI tool was used while writing the proofs or in the exposition.
\bibliography{Main}
\bibliographystyle{abbrv}

\end{document}